\documentclass[12pt]{article}
\usepackage[top=2.5cm,bottom=3cm,left=2.5cm,right=2.5cm,centering]{geometry}
\usepackage[utf8]{inputenc}
\usepackage[T1]{fontenc}
\usepackage{authblk,lmodern}
\usepackage{amsmath,amssymb,amsthm,mathtools}
\usepackage{microtype}
\usepackage{tikz}
\usepackage[hidelinks]{hyperref}
\newtheorem{theorem}{Theorem}
\newtheorem{conjecture}[theorem]{Conjecture}

\newtheorem{lemma}[theorem]{Lemma}
\newtheorem{claim}{Claim}

\makeatletter
\renewenvironment{proof}[1][\proofname]{%
  \par\pushQED{\qed}%
  \normalfont\topsep6\p@\@plus6\p@\relax
  \trivlist
  \item[\hskip\labelsep\normalfont\bfseries #1\@addpunct{.}]\ignorespaces
}{%
  \popQED\endtrivlist\@endpefalse
}
\makeatother

\newenvironment{claimproof}{\begin{proof}}{\end{proof}}

\allowdisplaybreaks[2]
\AtBeginDocument{%
  \setlength{\abovedisplayskip}{10pt plus 2pt minus 3pt}%
  \setlength{\belowdisplayskip}{10pt plus 2pt minus 3pt}%
}
\newcommand{\MM}{\mathcal{M}}
\newcommand{\TT}{\mathcal{T}}
\newcommand{\dif}{\mathbin{\triangle}}
\hypersetup{
  pdftitle={A proof of a conjecture on the maximum size of a spanning eulerian subgraph},
  pdfauthor={Lei Zhang and Weihua Yang},
  pdfsubject={A sharp lower bound for the maximum size of a spanning eulerian subgraph},
  pdfkeywords={supereulerian graph, spanning eulerian subgraph, hamilton cycle, perfect matching}
}
\title{A proof of a conjecture on the maximum size
    of a spanning eulerian subgraph}
\author[1]{Lei Zhang}
\author[1,*]{Weihua Yang}
\affil[1]{\small Department of Mathematics, Taiyuan University of Technology,
  Taiyuan 030024, China}
\date{}

\begin{document}
\maketitle
\begingroup
\renewcommand{\thefootnote}{\fnsymbol{footnote}}
\footnotetext[1]{Corresponding author.\\
E-mail addresses: zhanglei04@tyut.edu.cn (L. Zhang),
  yangweihua@tyut.edu.cn (W. Yang).}
\endgroup

\begin{abstract}
    Let $G$ be a nontrivial simple supereulerian graph with
    $m$ edges, and let $h(G)$ denote the maximum number of
    edges in a spanning eulerian subgraph of $G$.
    Catlin conjectured that $h(G)\geq 2m/3$.
    In 2004, Li, Li and Mao disproved this conjecture and
    conjectured that $h(G)\geq 3m/5$.
    In this paper, we show that $h(G)\geq (3m+4)/5$ unless $G$ is
    isomorphic to $K_4$, $K_{3,3}$ or the triangular prism.
\end{abstract}

{\small\noindent\textbf{Keywords:} Supereulerian graph; eulerian
subgraph;  hamilton cycle;  perfect matching\par}

\section{Introduction}

All graphs are finite and simple unless otherwise stated.
We follow Bondy and Murty~\cite{BondyMurty} for terminology
and notation.

A graph is \emph{even} if every vertex has even degree.
In particular, an even graph may have isolated vertices.
A connected even graph is called \emph{eulerian}.
A graph $G$ is \emph{supereulerian} if it contains a spanning
eulerian subgraph. We write $n=|V(G)|$ and $m=|E(G)|$.

Pulleyblank~\cite{Pulleyblank} proved that determining whether
a graph is supereulerian is NP-complete even for planar graphs.
Given a supereulerian graph $G$, a natural question is how
large a spanning eulerian subgraph of $G$ can be in terms
of the size of $G$. Let $h(G)$ denote the maximum number
of edges in a spanning eulerian subgraph of $G$.

In a cubic graph, every spanning eulerian subgraph is a
hamilton cycle. Thus $h(G)=n=2m/3$ for every cubic
supereulerian graph $G$. Motivated by this observation,
Catlin (see~\cite{LiLiMao}) conjectured that $h(G)\geq 2m/3$
for every nontrivial supereulerian graph $G$.

In 1995, Chen and Lai~\cite[Problem~8.8]{ChenLai} asked how
small the ratio $h(G)/m$ can be for a nontrivial supereulerian
graph $G$, allowing parallel edges. In 2004, Li, Li and
Mao~\cite{LiLiMao} disproved Catlin's conjecture by constructing
an infinite family of simple supereulerian graphs for which
$h(G)/m$ tends to $3/5$. They proposed the following conjecture.

\begin{conjecture}[Li, Li and Mao~\cite{LiLiMao}]\label{conj:li}
    Every nontrivial simple supereulerian graph $G$ with
    $m$ edges satisfies $h(G)\geq 3m/5$.
\end{conjecture}

Li, Li and Mao~\cite{LiLiMao} also studied this problem
for regular graphs. They showed that if $G$ is an
$r$-regular supereulerian graph, then $h(G)\geq 2m/3$
for $r\neq 5$ and $h(G)>3m/5$ for $r=5$.
The latter bound was improved by Haghparast and
Kiani~\cite{HaghparastKiani} and further improved by
Chen and Hong~\cite{ChenHong}. Li and Li~\cite{LiLi2010} proved that $h(G)\geq 2m/3$
for every supereulerian graph $G$ with at most four
vertices of odd degree.

The \emph{triangular prism} is the graph obtained from two
vertex-disjoint triangles by adding a perfect matching between them.
We prove Conjecture~\ref{conj:li} in the following stronger form.

\begin{theorem}\label{thm:main}
    Let $G$ be a nontrivial simple supereulerian graph with $m$ edges.
    Unless $G$ is isomorphic to $K_4$, $K_{3,3}$ or the triangular
    prism, we have $h(G)\geq (3m+4)/5$.
\end{theorem}

Since $h(G)=2m/3$ for each of the three exceptional
graphs, Theorem~\ref{thm:main} implies that
$h(G)>3m/5$ for every nontrivial simple supereulerian
graph $G$. Together with the construction of Li, Li
and Mao~\cite{LiLiMao}, this shows that the infimum
of $h(G)/m$ over all such graphs is $3/5$ and is
never attained.

A closely related problem concerns the maximum size of
an even factor of a graph. An \emph{even factor} of $G$
is a spanning subgraph in which every vertex has positive
even degree. Clearly, a connected even factor of a
nontrivial graph is precisely a spanning eulerian subgraph.

Lai and Chen~\cite{LaiChen1999} proved that every
2-edge-connected graph $G$ with $\delta(G)\geq 3$
has an even factor with at least $2m/3$ edges.
Improving an earlier bound of Favaron and
Kouider~\cite{FavaronKouider}, F.~Chen and
G.~Fan~\cite{ChenFan2016} proved that every graph $G$
admitting an even factor has an even factor with at least
$4(m+1)/7$ edges, and that this bound is sharp.
Further refinements involving the number of vertices
of degree two can be found in~\cite{ChengZhangZhu,ChenFan2018}.

The paper is organized as follows.  In Section~2, we prove Theorem~\ref{thm:main}.
In Section~3, we discuss the sharpness of our result.

\section{Proof of Theorem~\ref{thm:main}}

For $T\subseteq E(G)$, we also use $T$ to denote the
spanning subgraph $(V(G),T)$. We identify a cycle with
its edge set when convenient. The symmetric difference
of two sets $A$ and $B$ is defined by
$A\dif B=(A\setminus B)\cup(B\setminus A)$.

For $S\subseteq E(G)$, let $G/S$ denote the multigraph
obtained from $G$ by contracting all edges of $S$ and
deleting all resulting loops. Parallel edges are retained
and distinguished by their original edge labels.
The vertices of $G/S$ correspond to the components of
$(V(G),S)$, including isolated vertices.
For $v\in V(G)$, we denote its image in $G/S$ by $v'$.

A perfect matching of a graph $G$ is a set of edges
such that every vertex of $G$ is incident with exactly
one of these edges. Let $\MM(G)$ denote the set of all
perfect matchings of $G$.
We shall use the following theorem of Little.

\begin{theorem}[Little~\cite{Little}]\label{thm:matching}
    Let $G$ be a simple graph. Then $|\MM(G)|$ is even
    if and only if there exists a nonempty set
    $U\subseteq V(G)$ such that every vertex of $G$
    has an even number of neighbours in $U$.
\end{theorem}

Taking $U=V(G)$ in Theorem~\ref{thm:matching}, we see
that every even graph with at least one vertex has
an even number of perfect matchings. This conclusion
extends to loopless multigraphs when parallel edges
are counted separately. Indeed, deleting two parallel
edges preserves both the degree parities and the parity
of the number of perfect matchings, since the perfect
matchings containing one of these edges can be paired
off by exchanging them.

\begin{lemma}\label{lem:parity}
    Let $G$ be a graph with $n$ vertices and $m$ edges
    in which every spanning eulerian subgraph is a
    hamilton cycle. If a nonempty set $S\subseteq E(G)$
    is contained in an odd number of hamilton cycles
    of $G$, then $|S|\geq 2m-3n+2$.
\end{lemma}

\begin{proof}
    Let $s=|S|$ and let $\TT$ be the family of all even
    spanning subgraphs of $G$ containing $S$.
    By hypothesis, the connected members of $\TT$ are
    precisely the hamilton cycles of $G$ containing $S$.
    Thus $\TT$ has an odd number of connected members.

    Fix an edge $e=uv\in S$ and let
    $S_0=S\setminus\{e\}$.
    Since $S$ is contained in a hamilton cycle, deleting
    $e$ from this cycle gives a hamilton $u,v$-path
    containing $S_0$. Hence $S_0$ is a forest with
    $s-1$ edges, and $(G-e)/S_0$ has $n-s+1$ vertices.
    Moreover, if $u'=v'$, then $S_0$ contains the entire
    hamilton $u,v$-path. In this case, $S$ itself is a
    hamilton cycle and $n-s+1=1$.

    Let
    \[
    Y=
    \begin{cases}
        ((G-e)/S_0)-u',
        & \text{if $n-s+1$ is odd},\\
        ((G-e)/S_0)-\{u',v'\},
        & \text{if $n-s+1$ is even}.
    \end{cases}
    \]
    Using the original edge labels, we regard $E(Y)$
    as a subset of $E(G)\setminus S$.
    For each $T\in\TT$, let $Y_T$ be the spanning
    subgraph of $Y$ with edge set $E(Y)\cap T$.
    Equivalently, $Y_T$ is obtained by replacing $G$
    with $T$ in the definition of $Y$.

    We first show that $\sum_{T\in\TT}|\MM(Y_T)|$ is odd.     In what follows, parallel edges are counted separately,
    and the graph with no vertices is regarded as having
    exactly one perfect matching.

    If $T$ is connected, then $T-e$ is a hamilton
    $u,v$-path. Since $S_0\subseteq E(T-e)$, the graph
    $(T-e)/S_0$ is still a path.
    By the definition of $Y_T$, deleting $u'$ and
    possibly $v'$ leaves either a path of even order
    or the graph with no vertices.
    In either case, $|\MM(Y_T)|=1$.

    If $T$ is disconnected, let $K$ be a component of
    $T$ not containing $e$. Since $T$ is even, so is $K$.
    Contracting edges and deleting loops preserve the
    evenness of $K$. Moreover, neither $u$ nor $v$
    belongs to $V(K)$. Thus $K$ gives rise to a
    nonempty even component of $Y_T$.
    By the multigraph extension of Theorem~\ref{thm:matching}
    given above, this component has an even number of perfect
    matchings. Since the number of perfect matchings of a graph
    is the product of the numbers of perfect matchings of its
    components, $|\MM(Y_T)|$ is even.

    Since $\TT$ has an odd number of connected members,
    $\sum_{T\in\TT}|\MM(Y_T)|$ is odd.

    For each $M\in\MM(Y)$, let
    $\TT_M=\{T\in\TT:M\subseteq T\}$.
    By the definition of $Y_T$, we have
    $M\in\MM(Y_T)$ if and only if $M\subseteq T$.
    Counting the pairs $(T,M)$ with $T\in\TT$ and
    $M\in\MM(Y_T)$ in two ways, we obtain
    \[
    \sum_{T\in\TT}|\MM(Y_T)|
    =\sum_{M\in\MM(Y)}|\TT_M|
    \equiv 1\pmod 2.
    \]
    Hence there exists a perfect matching $M$ of $Y$
    such that $|\TT_M|$ is odd. Fix such an $M$.
    By the construction of $Y$, we have
    $M\cap S=\emptyset$ and
    $|M|=\lfloor(n-s)/2\rfloor$.

    We next show that $G-(S\cup M)$ is a forest.
    Suppose that $G-(S\cup M)$ contains a cycle $C$.
    For each $T\in\TT_M$, let $T'=T\dif E(C)$.
    Since $T$ is even, so is $T'$.
    Moreover, since $E(C)\cap(S\cup M)=\emptyset$,
    we have $S\cup M\subseteq T'$.
    Hence $T'\in\TT_M$.
    Note that $T'\neq T$ and $T'\dif E(C)=T$.
    Thus the members of $\TT_M$ can be paired off,
    contrary to the fact that $|\TT_M|$ is odd.
    Consequently, $G-(S\cup M)$ is a forest and hence
    has at most $n-1$ edges. It follows that
    \[
    m\leq n-1+|S|+|M|
    =n-1+s+\left\lfloor\frac{n-s}{2}\right\rfloor
    \leq\frac{3n+s-2}{2}.
    \]
    Therefore, $|S|\geq 2m-3n+2$.
\end{proof}

A symmetric odd cycle is a digraph obtained from an
odd cycle by replacing each edge with two oppositely
directed arcs. We shall use the following special case
of the directed version of Brooks' theorem.

\begin{theorem}[{Aboulker and Aubian~\cite[Theorem~1.2]{AboulkerAubian}}]\label{thm:brooks}
    Let $D$ be a digraph without loops or parallel arcs
    whose underlying graph is connected. Suppose that
    $d_D^+(v)=d_D^-(v)=2$ for every $v\in V(D)$.
    If $D$ is not a symmetric odd cycle, then $V(D)$
    can be partitioned into two sets $A$ and $B$ such
    that both $D[A]$ and $D[B]$ are acyclic.
\end{theorem}

We next apply Theorem~\ref{thm:brooks} to cubic
bipartite hamiltonian graphs.

\begin{lemma}\label{lem:cubic}
    Let $G$ be a cubic bipartite hamiltonian graph on
    $2r$ vertices, where $r\geq 4$. Then there exists
    a set $Z\subseteq E(G)$ with
    $|Z|\leq\lfloor r/2\rfloor$ such that $G-Z$
    has a unique hamilton cycle.
\end{lemma}

\begin{proof}
    Let $C$ be a hamilton cycle of $G$. Since $G$ is cubic,
    $M=E(G)\setminus E(C)$ is a perfect matching of $G$.
    Let $(U,W)$ be the bipartition of $G$, where
    $U=\{x_1,\ldots,x_r\}$ and $W=\{y_1,\ldots,y_r\}$.
    Label the vertices so that
    $M=\{x_iy_i:1\leq i\leq r\}$.

    Construct a digraph $D$ with $V(D)=\{1,\ldots,r\}$.
    For each edge $x_iy_j\in E(C)$, add an arc from $i$
    to $j$ in $D$. Since $C$ is connected, the underlying
    graph of $D$ is connected. Moreover,
    $d_D^+(i)=d_C(x_i)=2$ and $d_D^-(i)=d_C(y_i)=2$
    for every $i\in V(D)$. Since $E(C)\cap M=\emptyset$,
    $D$ has no loops. The simplicity of $G$ implies that
    $D$ has no parallel arcs.

    Suppose first that $D$ is not a symmetric odd cycle.
    By Theorem~\ref{thm:brooks}, $V(D)$ can be partitioned
    into two sets $A$ and $B$ such that both $D[A]$ and
    $D[B]$ are acyclic. Without loss of generality,
    assume that $|A|\geq |B|$.
    Let $Z=\{x_iy_i:i\in B\}$. Clearly,
    $|Z|=|B|\leq\lfloor r/2\rfloor$ and $C$ is a
    hamilton cycle of $G-Z$.

    Suppose that $G-Z$ has another hamilton cycle $Q$.
    Let $I=\{i:x_iy_i\in E(Q)\}$.
    Since $Q\neq C$ and $E(Q)\cap Z=\emptyset$, we have
    $\emptyset\neq I\subseteq A$.
    For each $i\in I$, since $x_iy_i\in E(Q)$, exactly
    one of the two edges of $C$ incident with $x_i$
    does not belong to $Q$, say $x_iy_j$.
    Since $d_G(y_j)=3$ and $d_Q(y_j)=2$, both remaining
    edges incident with $y_j$ belong to $Q$.
    In particular, $x_jy_j\in E(Q)$ and hence $j\in I$.
    By the construction of $D$, $ij$ is an arc of $D[I]$.
    Thus every vertex of $D[I]$ has positive outdegree,
    so $D[I]$ contains a directed cycle, contradicting
    the acyclicity of $D[A]$.
    Hence $C$ is the unique hamilton cycle of $G-Z$.

    Suppose now that $D$ is a symmetric odd cycle.
    By relabelling the edges of $M$ if necessary, we may
    assume that the vertices of $D$ occur in the cyclic
    order $1,2,\ldots,r$, with subscripts taken modulo $r$.
    Thus $N_G(x_i)=\{y_{i-1},y_i,y_{i+1}\}$ for each
    $1\leq i\leq r$.
    Let $e_i=y_ix_{i+1}$ for $1\leq i\leq r$ and put
    $Z=\{e_1,e_2\}$. Clearly,
    $|Z|=2\leq\lfloor r/2\rfloor$.
    Deleting all the edges $e_1,\ldots,e_r$ from $G$
    leaves the hamilton cycle
    $C'=x_1y_2x_2y_3x_3\cdots x_ry_1x_1$.

    Let $Q$ be any hamilton cycle of $G-Z$.
    If $e_i,e_{i+1}\notin E(Q)$, then both remaining
    edges incident with each of $x_{i+1}$ and $x_{i+2}$
    belong to $Q$. In particular, both $x_{i+1}y_{i+2}$
    and $x_{i+2}y_{i+2}$ belong to $Q$.
    Thus $e_{i+2}\notin E(Q)$.
    Starting with $e_1,e_2\notin E(Q)$, we conclude by
    induction that none of $e_1,\ldots,e_r$ belongs to
    $Q$. Hence $Q=C'$.

    This completes the proof.
\end{proof}

\begin{proof}[Proof of Theorem~\ref{thm:main}]
    Suppose that the theorem is false. Fix a number $m$
    for which a counterexample exists and choose a
    counterexample $G$ with $m$ edges and as many vertices
    as possible. Such a choice is possible since
    $\delta(G)\geq 2$ and hence $n\leq m$.
    Thus $5h(G)\leq 3m+3$, and $G$ is isomorphic to none
    of the three exceptional graphs.

    \begin{claim}\label{cl:hamilton}
        Every spanning eulerian subgraph of $G$ is a
        hamilton cycle.
    \end{claim}

    \begin{claimproof}
        Suppose that $G$ has a spanning eulerian subgraph $H$
        which is not a hamilton cycle. Then there exists a
        vertex $v\in V(G)$ with $d_H(v)\geq 4$.
        Fix an euler tour of $H$ and let $xv$ and $vy$ be
        two consecutive edges of this tour.
        Let $G'$ be the graph obtained from $G$ by deleting
        $xv$ and $vy$ and adding a new vertex $v'$ adjacent
        to $x$ and $y$.

        Since $d_H(v)\geq 4$, the euler tour of $H$ visits
        $v$ at least twice. Thus replacing the segment $xvy$
        by $xv'y$ in the tour gives a spanning closed trail
        of $G'$. Hence $G'$ is supereulerian.
        Conversely, identifying $v$ and $v'$ in any spanning
        eulerian subgraph of $G'$ gives a spanning eulerian
        subgraph of $G$ with the same number of edges.
        Hence $h(G')\leq h(G)$.

        Since $|E(G')|=m$ and $h(G')\leq h(G)$, we have
        $5h(G')\leq 3m+3$. Moreover, $d_{G'}(v')=2$, so
        $G'$ is isomorphic to none of the three exceptional
        graphs. Thus $G'$ is also a counterexample.
        However, $|V(G')|=n+1$, contrary to the choice of $G$.
    \end{claimproof}

    By Claim~\ref{cl:hamilton}, we have $h(G)=n$.
    Since $G$ is a counterexample, $5n\leq 3m+3$.
    Clearly, $n\geq 4$, as $K_3$ is not a counterexample.
    Let $k=2m-3n+2$. Since $3k-n=2(3m+3-5n)\geq 0$,
    we have
    \begin{equation}\label{eq:nk}
        4\leq n\leq 3k.
    \end{equation}
    In particular, $k\geq 2$.
    For each $v\in V(G)$, let $E_G(v)$ denote the set of
    edges incident with $v$. For each $S\subseteq E(G)$,
    let $c(S)$ denote the number of hamilton cycles of $G$
    containing $S$.

    \begin{claim}\label{cl:even}
        For every $Z\subseteq E(G)$ with $|Z|<k$, the graph
        $G-Z$ has an even number of hamilton cycles.
    \end{claim}

    \begin{claimproof}
        By Claim~\ref{cl:hamilton} and Lemma~\ref{lem:parity},
        $c(S)$ is even for every $S\subseteq E(G)$ with
        $0<|S|<k$. We first show that $c(\emptyset)$ is
        also even.

        Suppose that $c(\emptyset)$ is odd.
        If $G$ has a vertex $v$ of degree two, then every
        hamilton cycle of $G$ contains both edges incident
        with $v$. Thus, for any edge $e$ incident with $v$,
        we have $c(\{e\})=c(\emptyset)$, a contradiction
        since $k\geq 2$. Hence $\delta(G)\geq 3$.

        Fix a vertex $v\in V(G)$. Since every hamilton cycle
        of $G$ contains exactly two edges incident with $v$,
        we have
        \[
        c(\emptyset)=
        \sum_{\substack{S\subseteq E_G(v)\\ |S|=2}}c(S).
        \]
        Since $c(\emptyset)$ is odd, there exists a set
        $S\subseteq E_G(v)$ with $|S|=2$ such that $c(S)$
        is odd. It follows that $k\leq 2$ and hence $k=2$.
        Consequently, $2m=3n$ and, by~\eqref{eq:nk},
        $n\leq 6$.
        Since $\delta(G)\geq 3$ and $2m=3n$, $G$ is cubic.
        Thus $n=4$ or $n=6$. If $n=4$, then $G\cong K_4$.
        If $n=6$, then $G$ is isomorphic to the triangular
        prism or $K_{3,3}$. This contradicts the choice of $G$.

        Therefore, $c(S)$ is even for every $S\subseteq E(G)$
        with $|S|<k$. Let $\mathcal{C}$ be the family of all
        hamilton cycles of $G$. Counting the pairs $(S,C)$
        with $C\in\mathcal{C}$ and $S\subseteq E(C)\cap Z$
        in two ways, we obtain
        \[
        \sum_{C\in\mathcal{C}}2^{|E(C)\cap Z|}
        =\sum_{S\subseteq Z}c(S)
        \equiv 0\pmod 2.
        \]
        Since $2^{|E(C)\cap Z|}$ is odd if and only if
        $E(C)\cap Z=\emptyset$, it follows that $G-Z$
        has an even number of hamilton cycles.
    \end{claimproof}

    \begin{claim}\label{cl:matching}
        We have $n=3k$, $m=5k-1$, and $n$ is even.
        Moreover, $V(G)$ has a partition $(U,W)$ such
        that the spanning subgraph of $G$ consisting of all
        edges joining $U$ and $W$ is cubic and hamiltonian.
    \end{claim}

    \begin{claimproof}
        By Claim~\ref{cl:hamilton}, $G$ is hamiltonian.
        Let $C=v_1v_2\cdots v_nv_1$ be a hamilton cycle of $G$
        and let $e=v_nv_1$. Partition $E(G)\setminus E(C)$
        into two sets $B$ and $B'$ by putting
        \[
        B=\{v_iv_j\in E(G)\setminus E(C):
        i<j,\ j\equiv n\pmod 2\}
        \]
        and $B'=E(G)\setminus(E(C)\cup B)$.

        We first show that every hamilton cycle of $G$
        containing $e$ and distinct from $C$ meets both
        $B$ and $B'$.
        Let $Q$ be such a hamilton cycle and choose an edge
        $v_iv_j\in E(Q)\setminus E(C)$ with $i<j$ such that
        $j$ is as large as possible. Clearly, $i\leq j-2$.
        If $j<n$, then, by the choice of $j$, both edges
        of $C$ incident with $v_{j+1}$ belong to $Q$.
        Thus the two neighbours of $v_j$ in $Q$ are $v_i$
        and $v_{j+1}$. If $j=n$, then the two neighbours of
        $v_j$ in $Q$ are $v_i$ and $v_1$, since $e\in E(Q)$.
        In either case, $v_{j-1}v_j\notin E(Q)$.
        Since $d_Q(v_{j-1})=2$ and again by the choice of $j$,
        there exists an edge
        $v_\ell v_{j-1}\in E(Q)\setminus E(C)$ with
        $\ell\leq j-3$.
        As $j$ and $j-1$ have opposite parity, one of $v_iv_j$
        and $v_\ell v_{j-1}$ belongs to $B$ and the other
        to $B'$.

        Since every edge of $E(G)\setminus E(C)$ incident
        with $v_n$ belongs to $B$, we have $d_{G-B}(v_n)=2$.
        Thus every hamilton cycle of $G-B$ contains $e$.
        As shown above, every hamilton cycle of $G$ containing
        $e$ and distinct from $C$ contains an edge of $B$.
        Hence $C$ is the unique hamilton cycle of $G-B$.
        By Claim~\ref{cl:even}, we have $|B|\geq k$.
        Similarly, $C$ is the unique hamilton cycle of $G-B'$
        containing $e$. Suppose that $|B'|\leq k-2$.
        By Claim~\ref{cl:even}, both $G-B'$ and
        $G-(B'\cup\{e\})$ have an even number of hamilton
        cycles. However, deleting $e$ from $G-B'$ decreases
        the number of hamilton cycles by exactly one,
        a contradiction. Hence $|B'|\geq k-1$.

        By the definition of $k$ and~\eqref{eq:nk}, we have
        \[
        2k-1\leq |B|+|B'|
        =m-n=\frac{n+k-2}{2}
        \leq 2k-1.
        \]
        Thus equality holds throughout, and hence
        \[
        n=3k,\qquad m=5k-1,\qquad
        |B|=k,\qquad |B'|=k-1.
        \]

        For each vertex $x\in V(G)$, consider the cyclic
        ordering of $C$ starting at $x$ and keeping the
        same direction. We count an edge
        $xy\in E(G)\setminus E(C)$ at $x$ if the position
        of $y$ in this ordering has the same parity as $n$.
        We next show that exactly one edge is counted at
        each vertex.

        Since the initial vertex of $C$ was chosen arbitrarily,
        it suffices to show that exactly one edge of $B$
        is incident with $v_1$. To this end, relabel the
        vertices of $C$ by setting $w_i=v_{i+1}$ for
        $1\leq i\leq n-1$ and $w_n=v_1$.
        Define $\widetilde B$ in the same way as $B$ with
        respect to the ordering $w_1,w_2,\ldots,w_n$.
        Applying the above argument with $w_nw_1=v_1v_2$
        in place of $e$, we obtain $|\widetilde B|=k$.
        Observe that the index of each vertex other than $v_1$
        decreases by one, while the index of $v_1$ becomes $n$.
        Thus every edge of $E(G)\setminus E(C)$ not incident
        with $v_1$ changes its class, and every edge of
        $E(G)\setminus E(C)$ incident with $v_1$ belongs to
        $\widetilde B$. Hence
        $\widetilde B=B'\cup (B\cap E_G(v_1))$.
        Since $|\widetilde B|=k$ and $|B'|=k-1$, we have
        $|B\cap E_G(v_1)|=1$.

        Suppose now that $n$ is odd. Let $xy$ be an arbitrary
        edge of $E(G)\setminus E(C)$. Suppose that $y$ occupies
        the $j$th position when $x$ is the initial vertex.
        Then $x$ occupies the $(n-j+2)$th position when $y$
        is the initial vertex. Since $n$ is odd, $j$ and
        $n-j+2$ have opposite parity. Thus $xy$ is counted
        at exactly one of its ends.
        Since exactly one edge is counted at each vertex and
        each edge of $E(G)\setminus E(C)$ is counted exactly
        once, we have $m-n=n$. However, $m-n=2k-1<3k=n$,
        a contradiction. Hence $n$ is even.

        Let $U=\{v_1,v_3,\ldots,v_{n-1}\}$ and
        $W=\{v_2,v_4,\ldots,v_n\}$.
        Clearly, the vertices of $C$ alternate between
        $U$ and $W$.
        For each $x\in U$, when $x$ is taken as the initial
        vertex of $C$, the vertices of $U$ occupy the odd
        positions and those of $W$ occupy the even positions.
        Since $n$ is even and exactly one edge is counted
        at $x$, there exists exactly one edge of
        $E(G)\setminus E(C)$ joining $x$ to a vertex of $W$.
        Similarly, for each $y\in W$, there exists exactly
        one edge of $E(G)\setminus E(C)$ joining $y$ to
        a vertex of $U$.

        Let $M$ be the set of all edges of $E(G)\setminus E(C)$
        joining $U$ and $W$. Then $M$ is a perfect matching
        of $G$. Let $J$ be the spanning subgraph of $G$
        consisting of all edges joining $U$ and $W$.
        Since $E(J)=E(C)\cup M$, it follows that $J$ is
        a cubic bipartite hamiltonian graph.
    \end{claimproof}

    Let $(U,W)$ be a partition of $V(G)$ as in
    Claim~\ref{cl:matching}, and let $J$ be the spanning
    subgraph of $G$ consisting of all edges joining $U$
    and $W$. Since $J$ is cubic and bipartite, we have
    $|U|=|W|=n/2$. Since $n=3k$ is even, $k$ is even. If $k=2$, then
    $n=6$ and $m=9$. It follows that $G=J\cong K_{3,3}$,
    contrary to the choice of $G$. Hence $k\geq 4$.

    Since $n=3k$, $m=5k-1$ and $J$ is cubic, we have
    \[
    |E(G[U])|+|E(G[W])|
    =m-\frac{3n}{2}
    =\frac{k-2}{2}.
    \]
    Without loss of generality, assume that
    $|E(G[U])|\leq |E(G[W])|$.
    Let $F=E(G[U])$. Then $|F|\leq (k-2)/4$.

    We show that every hamilton cycle of $G-F$ is contained
    in $J$. Let $Q$ be a hamilton cycle of $G-F$.
    Since $U$ is an independent set of $G-F$, every edge
    of $Q$ incident with a vertex of $U$ joins $U$ and $W$.
    There are exactly $2|U|=n$ such edges.
    Thus every edge of $Q$ belongs to $J$.
    Consequently, $G-F$ and $J$ have exactly the same
    hamilton cycles.

Since $n=3k\geq 12$, by Lemma~\ref{lem:cubic},
there exists a set $Z\subseteq E(J)$ with
$|Z|\leq\lfloor n/4\rfloor$ such that $J-Z$
has a unique hamilton cycle.
    It follows that $G-(F\cup Z)$ also has a unique
    hamilton cycle. However,
    \[
    |F\cup Z|
    \leq \frac{k-2}{4}+\frac{n}{4}
    =\frac{k-2}{4}+\frac{3k}{4}
    =k-\frac12<k,
    \]
    contradicting Claim~\ref{cl:even}.
    This completes the proof.
\end{proof}
\section{Sharpness}\label{sec:sharpness}

The three exceptions in Theorem~\ref{thm:main} are necessary.
Each of $K_4$, $K_{3,3}$ and the triangular prism is cubic
and hamiltonian, so $h(G)=|V(G)|$ for each of these graphs.
Thus $5h(G)-3|E(G)|$ is $2$ for $K_4$ and $3$ for both
$K_{3,3}$ and the triangular prism.

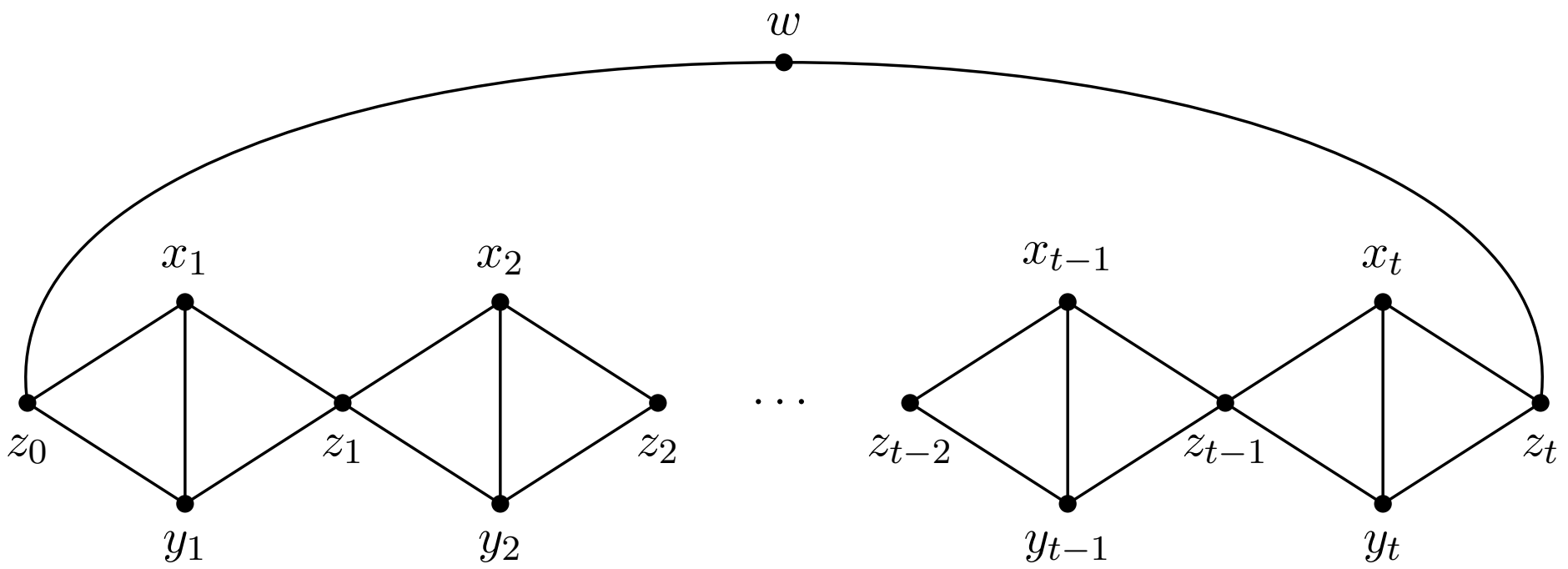
\begin{figure}[htbp]
    \centering
    \begin{tikzpicture}[
        line width=.65pt,
        line cap=round,
        line join=round,
        every node/.style={font=\small}
        ]

        \foreach \a/\i in {0/1,2.5/2,7/{t-1},9.5/t}{
            \begin{scope}[shift={(\a,0)}]
                \draw (0,0)--(1.25,.8)--(2.5,0)
                --(1.25,-.8)--cycle;
                \draw (1.25,.8)--(1.25,-.8);

                \fill (1.25,.8) circle (2pt)
                node[above=2pt] {$x_{\i}$};
                \fill (1.25,-.8) circle (2pt)
                node[below=2pt] {$y_{\i}$};
            \end{scope}
        }

        \node at (6,0) {$\cdots$};

        \draw (0,0) .. controls (-.5,3.6)
        and (12.5,3.6) ..
        (12,0) coordinate[midway] (w);

        \fill (w) circle (2pt)
        node[above=2pt] {$w$};

        \foreach \a/\i in {
            0/0,2.5/1,5/2,
            7/{t-2},9.5/{t-1},12/t
        }{
            \fill (\a,0) circle (2pt)
            node[below=3pt] {$z_{\i}$};
        }

    \end{tikzpicture}
    \caption{The graph $G_t$.}
    \label{fig:chain}
\end{figure}

We use the construction of Li, Li and Mao~\cite[p.~300, Fig.~2]{LiLiMao}
with a closing path of length two. For each positive integer $t$, take $t$ vertex-disjoint
copies of $K_4-e$ and designate the two vertices of
degree two in each copy as its left and right ends.
For $1\leq i<t$, identify the right end of the $i$th
copy with the left end of the $(i+1)$st copy.
Denote the ends of the $i$th copy by $z_{i-1}$ and
$z_i$, and its remaining vertices by $x_i$ and $y_i$.
Finally, join $z_0$ and $z_t$ by a path of length two
through a new vertex $w$ to obtain the graph $G_t$
shown in Fig.~\ref{fig:chain}.

Clearly, $G_t$ is planar and has $3t+2$ vertices and
$5t+2$ edges. The paths $z_{i-1}x_iy_iz_i$ for
$1\leq i\leq t$, together with $z_twz_0$, form a
hamilton cycle of $G_t$.

Let $H$ be a spanning eulerian subgraph of $G_t$.
Since $d_{G_t}(w)=2$, both edges incident with $w$
belong to $H$. For each $1\leq i\leq t$, the three
edges $wz_0$, $z_{i-1}x_i$ and $z_{i-1}y_i$ form
an edge cut of $G_t$. Since $H$ meets every edge cut
in an even number of edges, exactly one of
$z_{i-1}x_i$ and $z_{i-1}y_i$ belongs to $H$.
As $d_H(x_i)=d_H(y_i)=2$, it follows that
$x_iy_i\in E(H)$ and $H$ contains exactly three
edges of the $i$th copy of $K_4-e$.

Consequently,
\[
h(G_t)=3t+2=\frac{3|E(G_t)|+4}{5}.
\]
Thus infinitely many planar hamiltonian graphs attain
the bound in Theorem~\ref{thm:main}.

Finally, Theorem~\ref{thm:main} and the three exceptional cases
give $h(G)/|E(G)|>3/5$ for every nontrivial simple supereulerian
graph $G$. On the other hand,
\[
\frac{h(G_t)}{|E(G_t)|}
=\frac{3t+2}{5t+2}\longrightarrow\frac35
\quad\text{as }t\to\infty.
\]
Hence the infimum of $h(G)/|E(G)|$ remains $3/5$
even when restricted to planar hamiltonian graphs.

\section*{Declaration of generative AI use}

The authors used ChatGPT (OpenAI) to assist in developing the
mathematical arguments and in drafting and editing the manuscript.
The authors are responsible for the content of the manuscript.


\begin{thebibliography}{99}

    \bibitem{AboulkerAubian}
    P. Aboulker, G. Aubian,
    Four proofs of the directed Brooks' Theorem,
    Discrete Math. 346 (2023) 113193.

    \bibitem{BondyMurty}
    J. A. Bondy, U. S. R. Murty,
    Graph Theory,
    Graduate Texts in Mathematics, Vol. 244,
    Springer, London, 2008.

    \bibitem{ChenFan2016}
    F. Chen, G. Fan,
    Maximum even factors of graphs,
    J. Combin. Theory Ser. B 119 (2016) 237--244.

    \bibitem{ChenHong}
    F.-Y. Chen, Z.-M. Hong,
    Large spanning eulerian subgraphs of simple
    5-regular supereulerian graphs,
    Axioms 15 (2026) 842.

    \bibitem{ChenFan2018}
    J. Chen, G. Fan,
    Large even factors of graphs,
    J. Comb. Optim. 35 (2018) 162--169.

    \bibitem{ChenLai}
    Z.-H. Chen, H.-J. Lai,
    Reduction techniques for supereulerian graphs and
    related topics---a survey,
    in T.-H. Ku (Ed.), Combinatorics and Graph Theory '95,
    Vol. 1, World Scientific, Singapore, 1995, pp. 53--69.

    \bibitem{ChengZhangZhu}
    J. Cheng, C.-Q. Zhang, B.-X. Zhu,
    Even factors of graphs,
    J. Comb. Optim. 33 (2017) 1343--1353.

    \bibitem{FavaronKouider}
    O. Favaron, M. Kouider,
    Even factors of large size,
    J. Graph Theory 77 (2014) 58--67.

    \bibitem{HaghparastKiani}
    N. Haghparast, D. Kiani,
    Spanning eulerian subgraphs of large size,
    Graphs Combin. 35 (2019) 201--206.

    \bibitem{LaiChen1999}
    H.-J. Lai, Z.-H. Chen,
    Even subgraphs of a graph,
    in: Combinatorics, Graph Theory and Algorithms, Vol.~I,
    New Issues Press, Kalamazoo, MI, 1999, pp.~221--226.

    \bibitem{LiLiMao}
    D. Li, D. Li, J. Mao,
    On maximum number of edges in a spanning eulerian subgraph,
    Discrete Math. 274 (2004) 299--302.

    \bibitem{LiLi2010}
    D. Li, S. Li,
    A note on the maximum number of edges of a spanning eulerian subgraph,
    Ars Combin. 97A (2010) 279--286.

    \bibitem{Little}
    C. H. C. Little,
    The parity of the number of 1-factors of a graph,
    Discrete Math. 2 (1972) 179--181.

    \bibitem{Pulleyblank}
    W. R. Pulleyblank,
    A note on graphs spanned by eulerian graphs,
    J. Graph Theory 3 (1979) 309--310.

\end{thebibliography}
\end{document}